\documentclass[11pt,a4paper]{article}
\usepackage[T1]{fontenc}
\usepackage{lmodern}
\usepackage{amsmath,amssymb,amsthm}
\usepackage[margin=0.95in]{geometry}
\usepackage{microtype}
\usepackage{needspace}
\usepackage[hidelinks]{hyperref}
\hypersetup{pdftitle={Borel graphings of Polish group actions},pdfauthor={Xing-Yu Hu},pdfsubject={Integrated mathematical working manuscript}}
\newcommand{\K}{2^{\mathbb N}}
\newcommand{\N}{\mathbb N}
\newcommand{\cl}{\operatorname{cl}}
\newcommand{\Int}{\operatorname{int}}

\newtheorem{theorem}{Theorem}[section]
\newtheorem{proposition}[theorem]{Proposition}
\newtheorem{lemma}[theorem]{Lemma}
\newtheorem{corollary}[theorem]{Corollary}
\title{Borel graphings of Polish group actions}
\author{Xing-Yu Hu\\
School of Mathematics and Statistics, Hanjiang Normal University}
\date{8 November 2026}

\begin{document}
\maketitle

\begin{abstract}
Let $G$ be a Polish group acting in a Borel manner on a standard Borel space
$X$. We construct a triangle-free Borel graphing of the orbit equivalence
relation with componentwise diameter at most two and a Borel proper
three-coloring. We also construct a bipartite Borel graphing of diameter
at most three with a Borel proper two-coloring and a Borel orientation
of finite outdegree at each vertex. A bipartite Borel graphing of diameter at
most two exists precisely when the orbit relation is Borel, in which case
it can be chosen with a Borel proper two-coloring. Our construction gives a Borel decoder taking values in Cantor space.
Its domain meets each uncountable orbit in a dense $G_\delta$ set on which the
decoder is continuous in the quotient topology. On a Borel subset of the domain, comeager in each uncountable orbit, we
assign to each source and Cantor address a group element sending the source
to a point with that address. The assignment is jointly Borel and continuous
in the address for each fixed source.
For every prescribed identity neighborhood, we obtain a Borel parametrization
of the uncountable-orbit locus as a disjoint union of copies of Cantor space,
each compact in its orbit topology, with group-valued lifts that take values in
that neighborhood and are continuous in the Cantor coordinate. We also compare diameter bounds for
graphings admitting Borel orientations of finite outdegree at
each vertex. For any Borel equivalence relation, a bipartite Borel graphing of
diameter at most two with a Borel orientation of finite outdegree at every
vertex exists precisely when the relation admits a Borel selector. Without
requiring bipartiteness, every Polish-group orbit relation admits a Borel
graphing of diameter at most two with a Borel orientation of finite
outdegree at each vertex. For such relations, a Borel graphing whose components have finite
diameter and which admits a Borel orientation of uniformly bounded outdegree
exists precisely when the
restriction of the orbit relation to countably infinite orbits is compressible.
Under this condition the graphing may be chosen triangle-free with diameter
at most two and a Borel proper three-coloring, or bipartite with diameter at
most three and a Borel proper two-coloring. Both choices admit Borel
orientations of outdegree at most two.
\end{abstract}

\section{Introduction}

A Borel graphing of an equivalence relation on a standard Borel space $X$ is a symmetric irreflexive Borel subset of $X^2$ whose connectedness relation is the given equivalence relation \cite[Definition~1]{AKL}. We take the diameter of a graphing to be the supremum of its component diameters. An orbit equivalence relation of a Borel action of a Polish group is analytic and can fail to be Borel.

Arant, Kechris and Lutz asked whether every Polish group is graphic, meaning that each of its Borel actions admits a Borel graphing of the orbit relation \cite[Section~4, discussion preceding Proposition~35]{AKL}. They also asked whether closed subgroups of graphic Polish groups are graphic \cite[Question~3]{AKL}. They proved graphability for connected Polish groups and for automorphism groups of countable ultrahomogeneous structures in finite relational languages \cite[Corollary~43 and Theorem~44]{AKL}. The diameter-two bound is already known for path-connected Polish groups and for those automorphism groups \cite[the second remark after Corollary~43 and proof of Theorem~44]{AKL}. Their coding arguments for isomorphism of countable structures and for those automorphism groups recover the encoded bits from the resulting point, as does the infinite coding case of their countable product proof \cite[Lemma~31 and proofs of Theorems~37 and~44]{AKL}. Arant also reported Hou's result that non-Archimedean Polish groups with a compatible complete left-invariant metric are graphic \cite[p.~22]{ArantTalk}.

\paragraph{Principal result.}
Let $G$ be a Polish group acting in a Borel manner on a standard Borel space $X$. The $G$-orbit relation on $X$ admits a triangle-free Borel graphing of diameter at most two with a Borel proper three-coloring. There is also a Borel graphing of diameter at most three with a Borel proper two-coloring. The orbit relation admits a bipartite Borel graphing of diameter at most two if and only if the relation itself is Borel. In that case the graphing can be chosen with a Borel proper two-coloring.
In particular, Theorem~\ref{thm:main} answers both questions affirmatively.

The diameter-two conclusion does not extend to all Borel graphable equivalence relations, as Lutz showed in \cite[Theorem~1.1]{Lutz}.

For arbitrary Polish group actions, Arant, Kechris and Lutz showed that on uncountable orbits one can encode a real at a point in the orbit of a given source and recover the real using both the source and the resulting point \cite[Lemma~39 and Corollary~40]{AKL}. Using that encoding, they constructed a Borel hypergraph in which every pair in one orbit belongs to a hyperedge of size at most three lying within that orbit \cite[Theorem~64]{AKL}. Our construction gives a decoder that uses only the resulting point. We pair points by small group moves inside nested Borel regions, using the quotient topology on each orbit. At each stage we keep a finite set of group products along paths ending at each retained point. We use these sets to bound changes under left multiplication in a compatible complete metric on $G$, not necessarily left invariant. The estimates ensure convergence along each coding path. Using this decoder and the witness-coding idea of \cite[Proposition~10]{AKL}, we assign each coding point a rank above those of its two endpoints and join it to them if they are distinct and still nonadjacent.

Sullivan, Weiss and Wright used binary refinements in generic orbit equivalence \cite[Lemma~1.7 and Theorem~1.8]{SWW}. Golodets, Kulagin and Sinel'shchikov combined such refinements with finite control of earlier group values for generically ergodic cocycles \cite[Lemma~4.4(2)--(3), (7)--(8) of the author typescript]{GKS}. In the measured case, Danilenko used finite control of cocycle values and binary pairing over hyperfinite equivalence relations \cite[Propositions~1.6 and~1.8 of the author version]{Danilenko}. Here the paired points cover a comeager set in each uncountable orbit of the original action. The limiting group elements send the sources into the prescribed regions at every depth.

On the uncountable-orbit locus, Theorem~\ref{thm:decoder} gives the
Borel witness coding property of \cite[Definition~9]{AKL}, as we
explain after its proof. This property requires a Borel unfolding of the relation,
which specifies witnesses to equivalence \cite[Definition~8]{AKL}, and
a fixed Borel map into Cantor space. For each source and each prescribed
real, the map must assign to some equivalent point a real from which
both the prescribed real and a witness to equivalence with the source
are Turing computable. Hence \cite[Proposition~10]{AKL} already gives
a Borel graphing of diameter at most two on that locus. Our rank construction gives a triangle-free graphing with the same
diameter bound and a Borel proper three-coloring.
On the countable-orbit locus we use a separate construction.

For each prescribed identity neighborhood, the small-move estimates also
give a Borel partition of the uncountable-orbit locus into copies of Cantor
space, each compact in its orbit topology, with group-valued lifts that take
values in that neighborhood and are continuous in the Cantor coordinate.

For orbit relations of Polish-group actions, requiring a Borel orientation of finite outdegree
at every vertex strengthens the bipartite diameter-two criterion from
Borelness to smoothness, that is, Borel reducibility to equality \cite[p.~120]{ChenKechris}. Without
requiring bipartiteness, a graphing of diameter at most two with such an
orientation always exists.
Requiring a common finite upper bound on outdegree and finite component
diameters instead leads to the compressibility criterion in
Section~\ref{sec:uniform}. Section~\ref{sec:analytic-boundary} examines
which conclusions persist for general analytic equivalence relations.

\section{Orbit topologies and regular open traces}

Write $gx$ for the action, $1$ for the identity of $G$, $Gx=\{gx:g\in G\}$ for the orbit of $x$, and $G_x=\{g\in G:gx=x\}$ for its stabilizer. The action map on $G\times X$ is jointly Borel. The stabilizer $G_x$ is closed by Miller's theorem \cite[Theorem~$2'$]{Miller}. Give $Gx$ the Polish topology transported from the quotient $G/G_x$ by the bijection $gG_x\mapsto gx$. The map $q_x\colon G\to Gx$ given by $q_x(g)=gx$ is continuous and open in this topology. Since $q_{gx}(h)=q_x(hg)$, the topology is independent of the point used to define it. We call it the homogeneous topology of the orbit. For Borel $A\subseteq X$, the set $q_x^{-1}(A\cap Gx)$ is Borel. Since the quotient Borel structure on $G/G_x$ agrees with that induced by the quotient topology \cite[p.~167, Remark preceding Theorem~$2'$]{Miller}, $A\cap Gx$ is Borel in the homogeneous topology. Each element of $G$ acts on every orbit by a homeomorphism in that topology.

Fix a countable dense subgroup $\Lambda\subseteq G$ and a countable basis $\mathcal V$ of open neighborhoods of $1$. The set $X_{\mathrm c}$ of points with countable orbits is Borel. The subgroup $G_x$ has countable index precisely when it is open. A closed subgroup of countable index is open by the Baire category theorem, and an open subgroup has countable index by second countability. By closedness, $G_x$ contains $V\in\mathcal V$ exactly when $\Lambda\cap V\subseteq G_x$. The openness of the stabilizer is therefore a Borel condition. On $X_{\mathrm c}$ every transporter coset between points of one orbit is open, so it meets $\Lambda$. The orbit relation there is the union of the graphs of $x\mapsto\lambda x$ for $\lambda\in\Lambda$. In particular the orbit relation is Borel on $X_{\mathrm c}$. This is the countable-orbit reduction used in \cite[Proposition~35]{AKL}.

Write $Y=X\setminus X_{\mathrm c}$ for the invariant Borel subspace of points with uncountable orbits. If $Y=\varnothing$, the construction on $X_{\mathrm c}$ in Section~\ref{sec:graph} suffices for Theorem~\ref{thm:main}. Fix a compatible complete metric $D$ on $G$, bounded by one, and write $B_D(h,r)$ for the open ball of radius $r$ about $h$. We use $\N=\{0,1,2,\ldots\}$.

For a Borel set $A\subseteq Y$, define
\[
 R(A)=\{x\in Y:\text{ for some }V\in\mathcal V,\ 
                   \{g\in V:gx\in A\}\text{ is comeager in }V\}.
\]
The Borel category quantifier \cite[Theorem~16.1]{Kechris} implies that $R(A)$ is Borel. On each orbit $O$, its trace is the regular open set that agrees with $A\cap O$ modulo a meager set. Here regular open means equal to the interior of its closure. For related results on Vaught transforms and the componentwise Baire property, see Chen \cite[(3.2.13), Corollary~3.3.9]{ChenPointFree} and \cite[Corollary~3.6.7]{Chen}. The orbitwise description uses the restriction $q_x\colon V\to Vx$, an open continuous surjection. Under an open continuous surjection between Polish spaces, a set with the Baire property is meager if and only if its inverse image is meager. The inverse image of a closed nowhere dense set is closed and nowhere dense. Conversely, a nonmeager set with the Baire property is comeager in some nonempty open set, whose inverse image is also nonempty and open. The sets $Vx$ form a neighborhood basis at $x$ in $O$. Consequently $R(A)\cap O$ is the union of all open sets in $O$ on which $A\cap O$ is comeager. If $A\cap O$ agrees with an open $U\subseteq O$ modulo a meager set, this union is $\Int_O\cl_O U$ \cite[Theorem~8.29 and Exercise~8.30]{Kechris}. In particular $R$ is monotone, fixes sets with regular open orbit traces, and sends disjoint sets to disjoint sets. For the last assertion, any nonempty open intersection of two representatives would contain two disjoint comeager sets.

Let $U\subseteq Y$ be Borel with regular open orbit traces. For $x\in Y$ and any open $B\subseteq G$,
\begin{equation}
 Bx\subseteq U
 \quad\Longleftrightarrow\quad
 \lambda x\in U\quad\text{for every }\lambda\in\Lambda\cap B .
 \label{eq:ball-test}
\end{equation}
The set $q_x(\Lambda\cap B)$ is dense in $Bx$. If the right side holds,
then $Bx\subseteq\cl_{Gx}(U\cap Gx)$. Since $Bx$ is open in $Gx$ and
$U\cap Gx$ is regular open, we get $Bx\subseteq U$. For $B=B_D(h,r)$,
\eqref{eq:ball-test} gives the Borel condition $D(\lambda,h)\ge r$ or
$\lambda x\in U$ for every $\lambda\in\Lambda$.

\Needspace{8\baselineskip}
\section{A common Cantor decoder on uncountable orbits}\label{sec:coding}

\begin{theorem}\label{thm:decoder}
There are Borel sets $Z\subseteq C\subseteq Y$, a Borel map $\beta\colon C\to\K$, and a Borel map $\gamma\colon Z\times\K\to G$ such that $Z\cap O$ is comeager in every homogeneous orbit $O$ in $Y$ and
\begin{equation}
 \gamma(x,a)x\in C,
 \qquad \beta(\gamma(x,a)x)=a
 \qquad (x\in Z,\ a\in\K).
 \label{eq:decoder}
\end{equation}
For each $x\in Z$, the map $a\mapsto\gamma(x,a)$ is continuous. For each
homogeneous orbit $O$ in $Y$, $C\cap O$ is a dense $G_\delta$ set and
$\beta\restriction(C\cap O)$ is continuous. With the fixed metric $D$,
for $x\in Z$, $a\in\K$ and $m\in\N$ we have
\[
 a\restriction m=\beta(x)\restriction m
 \quad\Longrightarrow\quad D(\gamma(x,a),1)<2^{-m}/2.
\]
\end{theorem}

\begin{proof}
At stage $n$ we construct a $\Lambda$-invariant Borel set $Z_n$ that is comeager in every orbit in $Y$, together with pairwise disjoint Borel sets $U_s\subseteq Y$ for $s\in2^n$. The sets $U_s$ have regular open orbit traces and their union contains $Z_n$. For each $y\in Z_n\cap U_s$, keep a nonempty finite set $H_n(y)\subseteq\Lambda$ and a radius $r_n(y)$ in $\{2^{-k}:k\in\N\}$. Both maps are Borel when their countable ranges carry the discrete Borel structure. Require $r_n(y)\le 2^{-n}$ and
\begin{equation}
 B_D(h,r_n(y))(h^{-1}y)\subseteq U_s
 \qquad (h\in H_n(y)).
 \label{eq:margin}
\end{equation}
The set $H_n(y)$ contains the products along coding paths ending at $y$ after $n$ stages. Start with $Z_0=U_\varnothing=Y$, $H_0(y)=\{1\}$ and $r_0(y)=1$.

Suppose stage $n$ has been constructed. Color each point of $Z_n$ by its triple $(s,H_n(y),r_n(y))$. For each color $(s,H,r)$, choose a symmetric open identity neighborhood $W$ such that
\begin{equation}
 D(uh,h)<r/4 \qquad (u\in W,\ h\in H).
 \label{eq:small-moves}
\end{equation}
Such a $W$ exists by continuity and finiteness of $H$. The neighborhoods may be chosen from a fixed countable symmetric identity basis. Two distinct vertices of that color are eligible for matching if one is obtained from the other by an element of $\Lambda\cap W$.

Fix a Borel injection $X\to\K$ and code eligible pairs by their lexicographically ordered endpoint codes. Applying \cite[Lemma~7.3]{KM} to this Borel family of two-element subsets of countable $\Lambda$-orbits in $Z_n$ gives a maximal Borel partial equivalence relation whose classes are eligible pairs. The partner map is a Borel involution.

The unmatched vertices are meager in each orbit in $Y$. Otherwise, the unmatched vertices of some color would be comeager in a nonempty open set $O_0$ of a homogeneous orbit. Fix $y\in O_0$. The set $W\cap q_y^{-1}(O_0)$ is an open neighborhood of $1$. Since $G_y$ is closed and not open, removing it from this neighborhood leaves a nonempty open set. Choose $u\in\Lambda$ in that set. Then
\[
 O_0\cap u^{-1}O_0\cap\{t:ut\ne t\}
\]
is nonempty and open in the orbit. The unmatched set of the chosen color and its inverse translate by $u$ are both comeager there. A point in their intersection gives an eligible edge between two unmatched vertices, contradicting maximality.

Orient each matched pair by the lexicographic order of the two point codes. Write the pair as $(y,z)$, with $z=uy$ for the first eligible $u$ in a fixed enumeration of $\Lambda$. Both endpoints have the same parent $U_s$. For $i\in\{0,1\}$, write $si$ for $s$ with the bit $i$ appended. Put $y$ in the Borel set $A_{s0}$ and $z$ in $A_{s1}$, and set $U_{si}=R(A_{si})$. The child regions are pairwise disjoint and $U_{si}\subseteq U_s$. If $M_n$ is the set of unmatched vertices, put
\[
 Z_{n+1}=Z_n\setminus\bigcup_{\lambda\in\Lambda}
  \lambda\left(M_n\cup\bigcup_{s\in2^n,\ i\in\{0,1\}}(A_{si}\setminus U_{si})\right).
\]
The removed set is Borel. It is meager in every orbit in $Y$, because each translate acts by a homeomorphism and $\Lambda$ is countable. Since $Z_{n+1}$ is $\Lambda$-invariant, either both endpoints of a matched pair survive or neither does. The surviving endpoints lie in their respective child regions.

For each retained pair $(y,z)$, set
\begin{align}
 H_{n+1}(y)&=H_n(y)\cup u^{-1}H_n(z), \notag\\
 H_{n+1}(z)&=H_n(z)\cup uH_n(y).
 \label{eq:histories}
\end{align}
Each endpoint retains its old products along with those obtained by crossing from its partner. At each retained endpoint $t$, choose the first radius in the sequence $1,1/2,1/4,\ldots$ that is at most half the common old radius and satisfies \eqref{eq:margin} for $H_{n+1}(t)$ and the child region containing $t$. For each $h\in H_{n+1}(t)$, the preimage of the child region under $g\mapsto g(h^{-1}t)$ is an open neighborhood of $h$ in $G$. A sufficiently small radius therefore works for all the finitely many $h$. The choice is Borel by \eqref{eq:ball-test}. This completes the induction.

Put $Z=\bigcap_n Z_n$. Fix $x\in Z$ and $a\in\K$. Start at $y_0=x$ with $h_0=1$. At stage $n$, stay at $y_n$ if it already has the child bit $a(n)$ and otherwise cross to its matched partner. The next point lies in $Z$ by $\Lambda$-invariance. In the two crossing directions replace $h_n$ by $uh_n$ or $u^{-1}h_n$, respectively, and leave it unchanged when staying. The recursion is Borel in $(x,a)$. By \eqref{eq:histories},
\[
 y_n=h_nx\in U_{a\restriction n},\qquad h_n\in H_n(y_n).
\]
Matched endpoints have the same old radius because they have the same color. Thus $r_{n+1}(y_{n+1})\le r_n(y_n)/2$ and \eqref{eq:small-moves} gives $D(h_{n+1},h_n)<r_n(y_n)/4$. The sequence converges in $G$, and its limit $\gamma(x,a)$ is jointly Borel. Summing the geometric bounds, with strict inequality for the first increment, gives
\[
 D(\gamma(x,a),h_n)<\tfrac12 r_n(y_n)<r_n(y_n).
\]
Now \eqref{eq:margin} with $h_n^{-1}y_n=x$ gives $\gamma(x,a)x\in U_{a\restriction n}$ for every $n$. For fixed $x$, $h_n$ depends only on the first $n$ bits of $a$, so the uniform tail bound $2^{-n}/2$ implies continuity of $a\mapsto\gamma(x,a)$. Composing with $q_x$ gives continuity of the realization in the homogeneous orbit.

Put $C=\bigcap_n\bigcup_{s\in2^n}U_s$. This Borel set contains $Z$ and has dense $G_\delta$ orbit traces since the union at depth $n$ is open on each orbit and contains $Z_n$. Nesting and disjointness give each $t\in C$ a unique address $\beta(t)$. The cylinder preimages $C\cap U_s$ show that $\beta$ is Borel, with continuous restrictions to $C\cap O$ for every orbit $O$. The realized point therefore has address $a$, giving \eqref{eq:decoder}. If $x\in Z$ and $a\restriction m=\beta(x)\restriction m$, we make no move for $m$ steps, so $h_m=1$ and $D(\gamma(x,a),1)<2^{-m}/2$.
\end{proof}

The finite placement method of \cite[proofs of Lemma~31 and Theorem~44]{AKL}
can be adapted to give \eqref{eq:decoder} with $Z=C=Y$ and lifts continuous
in the address for closed subgroups $G$ of $S_\infty$ in the following
two cases, where $S_\infty$ is the group of permutations of $\N$ with the
pointwise convergence topology. We use the equivariant
logic action representation
before \cite[Theorem~44]{AKL}. For a source structure $M$, a placement of
length $k$ is a map $p\colon\{0,\ldots,k-1\}\to\N$. It is safe if it extends
to an element of $G$. A total placement $f\in G$ produces the target
structure $N=f^{-1}M$, so $f$ is an isomorphism from $N$ to $M$.
For any safe prefix, some quantifier-free formula has both truth values
on the images of a longer initial segment under safe extensions of that
prefix. Otherwise all elements of $G$ extending the prefix would give
the same relabeled structure, so the stabilizer of $M$ would be open. Choose the
first such length-formula pair in a fixed countable enumeration. Among
safe extensions giving the prescribed bit, prefer the identity placement
if available, and otherwise take the first in a fixed enumeration. These
choices are Borel. Fix the completed placement $f$. In the target structure $N$, the safe total extensions of the identity prefix
of length $k$ are precisely the elements $q\in G$ fixing every $i<k$. In $M$, the safe total extensions of
$f\restriction k$ are exactly the elements $fq$. Since
$(fq)^{-1}M=q^{-1}N$, the corresponding finite extensions preserve truth
values. The target thus determines the same formula and length and recovers
the bit.

If $G$ is oligomorphic, meaning that it has finitely many orbits on $\N^k$
for each $k\ge1$ \cite[Section~4.1]{Cameron}, the pointwise stabilizer of each initial segment has
finitely many orbits on the unused positions. After a coding step with
prefix of length $k$, take the least representative of each such orbit and
extend the placement through the largest representative. Include the least
unused source element $b$ in the range. This is possible because for any
extension $f\in G$, some stabilizer element $h$ takes the representative of
the orbit of $f^{-1}(b)$ to $f^{-1}(b)$, so $fh$ places $b$ at that representative.
The additional prefix length depends only on $k$ and $G$, so it can be
recovered from the target structure. Again prefer the identity placement
among admissible extensions. It is admissible when the preceding prefix
is the identity.
This is the finite-type step of \cite[proof of Theorem~44]{AKL}
expressed by stabilizer orbits. The limit is bijective by the least-unused
rule and belongs to $G$ by closedness. If instead $G$ admits a compatible
complete left-invariant metric, no additional placement is necessary.
Elements $f_i\in G$ extending the successive prefixes are Cauchy because
$f_i^{-1}f_j\to1$ as $i,j\to\infty$. Their limit in $G$ extends every prefix.
In both cases the inverse of the placement is jointly Borel and continuous
in the address, since each coordinate of the placement and its inverse is
settled at a finite stage. If the first $m$ requested bits agree with the address
of the original structure, the identity preference keeps the placement
unchanged on the initial segment through stage $m$. Since each stage
places at least one element, the inverse placement fixes $0,\ldots,m-1$.
These pointwise stabilizers form an identity basis, giving the prefix
control used in Section~\ref{sec:rows}. This includes $S_\infty$, using the universal action of
\cite[Corollary~2.2]{BK}. The earlier coding of Knight and Marker is noted
in the remark following \cite[Theorem~29]{AKL}.

Suppose the orbit relation on $Y$ is essentially countable, that is,
Borel bireducible with a countable Borel equivalence relation
\cite[condition (A)]{Grebik}. For Polish-group
orbit relations this is equivalent to Borel reducibility to a countable
Borel equivalence relation \cite[equivalence of (A) and (D)]{Grebik}
\cite[Theorem~4.6]{KechrisCBER}.
Earlier results also give \eqref{eq:decoder} with $Z=C=Y$ and lifts
continuous in the address. By topological realization \cite[Theorem~1.1]{BK} and
\cite[Theorem~0.1]{Grebik}, there are Borel sets $S_n$ whose union
meets each orbit in a nonempty countable set. For each $n$ there
is an identity neighborhood $V_n$ with $V_ns\cap S_n=\{s\}$ for every
$s\in S_n$. Since the orbit relation is Borel, Lusin--Novikov \cite[Theorem~18.10]{Kechris} gives a
Borel partition of $Y$ by the least $n$ for which an orbit meets $S_n$.
Restrict $S_n$ to its corresponding piece and choose an open
identity neighborhood $W_n$ with
$W_n^{-1}W_n\subseteq V_n$. The sets $W_ns$ for distinct $s\in S_n$
are disjoint. The proof of \cite[Lemma~39]{AKL}, with the perfect
compact sets chosen inside $W_n$ and Cantor embeddings chosen by
nested basic open sets, gives Borel maps
$\eta_n\colon S_n\times\K\to W_n$ continuous in the second variable
such that $a\mapsto\eta_n(s,a)s$ is injective. Hence the map
$(s,a)\mapsto\eta_n(s,a)s$ is Borel and injective on each piece.
By Lusin--Souslin \cite[Corollary~15.2]{Kechris}, the inverse on its image is Borel. Its address
coordinate gives a common Borel decoder, which we extend by a fixed
address elsewhere. By Lusin--Novikov choose
$s(x)\in S_n\cap Gx$ Borelly on the $n$th piece. The transporter
sets $\{g:gx=s(x)\}$ are nonempty closed, and whether they meet
an open set is a Borel condition by the argument in
\cite[proof of Lemma~1.3]{Grebik}. The closed-set selection theorem
\cite[Theorem~12.13]{Kechris} gives a Borel $v(x)$ with $v(x)x=s(x)$.
Taking $\gamma(x,a)=\eta_n(s(x),a)v(x)$ and $Z=C=Y$ proves the
claimed special case.

For comparison with \cite[Definition~9]{AKL}, fix Borel injections
$i_0\colon Z\times G\times\K\to\K$ and $c\colon G\to\K$.
For $x,y\in Y$, let $t\in\K$ witness orbit equivalence if $x=y$ or
$t=c(g)$ for a group element $g$ with $gx=y$ or $gy=x$. This gives the
unfolding required in \cite[Definition~8]{AKL}. For $w\in C$ with $\beta(w)\in\operatorname{ran}(i_0)$, put
$(b,g,a)=i_0^{-1}(\beta(w))$ and assign to $w$ the interleaving of $a$
and $c(\gamma(b,\beta(w))g^{-1})$. Extend this assignment by a fixed
real elsewhere in $Y$. The witness relation and the assignment are
Borel by Lusin--Souslin.
For any $x\in Y$ and $a\in\K$, choose $b\in Z\cap Gx$ and $g\in G$
with $gb=x$. For $w=\gamma(b,i_0(b,g,a))b$, we have
$\beta(w)=i_0(b,g,a)$ and $\gamma(b,\beta(w))g^{-1}x=w$.
The code at $w$ thus computes both $a$ and a witness to $xEw$, where
$E$ is the orbit relation. Hence $E$ on $Y$ has the Borel witness
coding property, and ordinary diameter-two graphability also follows
from \cite[Proposition~10]{AKL}.

\section{Diameter and coloring bounds for Borel graphings}\label{sec:graph}

\begin{theorem}\label{thm:main}
For a Borel action of any Polish group on a standard Borel space $X$,
the orbit equivalence relation admits a triangle-free Borel graphing of
componentwise diameter at most two with a Borel proper three-coloring.
It also admits a bipartite Borel graphing of diameter at most three with
a Borel proper two-coloring. A bipartite Borel graphing of diameter at
most two exists if and only if the orbit relation is Borel. In the affirmative
case it can be chosen with a Borel proper two-coloring.
\end{theorem}

\begin{proof}

Let $E$ be the $G$-orbit equivalence relation. On the uncountable-orbit part $Y$, give $w\in C$ rank $r(w)=k$ if its address $\beta(w)$ begins with $k$ ones followed by a zero. Give rank zero to every other point of $Y$. Fix a Borel injection $i\colon Z\times G\times G\to\K$. For a triple $(b,g_0,g_1)$, put $x_j=g_jb$ for $j=0,1$ and use the marker
\[
 k=1+\max\{r(x_0),r(x_1)\},\qquad
 a=1^k0\,^\frown i(b,g_0,g_1),\qquad
 w=\gamma(b,a)b .
\]
Here $\frown$ denotes concatenation. In the address $\beta(w)=a$, the prefix determines the rank $k$ and the suffix determines the triple. Thus the marker map is Borel and injective. By Lusin--Souslin \cite[Corollary~15.2]{Kechris}, its image and its inverse on that image are Borel.

We use the following rule whenever a Borel set of markers is equipped with two Borel endpoint maps taking each marker to lower-rank points in its class. Process the positive ranks in increasing order, joining a marker to its endpoints if they are distinct and not already adjacent. Each stage adds the graphs of restricted Borel endpoint maps and their transposes. Their countable union is Borel, all edges stay in their classes, and every pair represented by a marker has distance at most two. Every pair of distinct equivalent points in $Y$ has a marker, since we can choose $b\in Z$ in their orbit and group elements sending $b$ to the two points.

A triangle would have a unique vertex of highest rank, whose two lower neighbors would have been adjacent when its edges were added, contrary to the rule. Each vertex has at most two lower neighbors, given by the endpoint maps if its edges were added. At each rank choose the first of three colors unused by these neighbors. This gives a Borel proper coloring.

To handle the countable orbits, fix a Borel injection $c\colon X\to\K$. On every nonsingleton
$\Lambda$-orbit let $n(x)$ be the least coordinate at which the codes
$c(\lambda x)$, $\lambda\in\Lambda$, take both bit values. This is a
Borel, $\Lambda$-invariant function on the Borel set of points with
nonsingleton $\Lambda$-orbits. Put these points in $A$ when
$c(x)(n(x))=0$, and put all other points in $X\setminus A$.
Every nonsingleton $G$-orbit meets both sides, since a closed
stabilizer containing $\Lambda$ is all of $G$.
On $X_{\mathrm c}$, where $E$ is Borel, retain all $E$-pairs across the
two sides. This gives complete bipartite graphs on nonsingleton orbits
and leaves singletons isolated. Together with the graph on $Y$, this
proves the first assertion.
If $E$ is Borel on all of $X$, the same complete bipartite
construction applies to $X$, with the indicator of $A$ giving a Borel
proper two-coloring.

Conversely, suppose that $E$ admits a bipartite Borel graphing $H$ of diameter at most two. For a Borel graph with bipartite components of diameter at most two, the connectedness relation is Borel if the set $I$ of isolated vertices is Borel. On $X\setminus I$, each component is complete bipartite. Two distinct nonadjacent vertices in this subspace belong to different components precisely when a third vertex is adjacent to exactly one of them. Thus the complement of the connectedness relation on $(X\setminus I)^2$ is analytic. The connectedness relation is itself analytic by the existence of finite paths, so it is Borel by the Souslin theorem \cite[Theorem~14.11]{Kechris}. Adding the diagonal on $I$ proves the fact. For the graphing $H$ of $E$, we have $I=\{x:\lambda x=x\text{ for every }\lambda\in\Lambda\}$ since the stabilizers are closed and $\Lambda$ is dense. Hence $I$ is Borel, proving the criterion.

\paragraph{Two colors and diameter at most three.}
On $Y$, color each point by the parity of its rank $r$. Both colors occur infinitely often in every orbit by \eqref{eq:decoder}. For a triple with distinct same-color endpoints, take $k$ in the marker formula to be the least integer greater than both endpoint ranks and of opposite parity to them. The suffix still recovers the triple, so the marker map is Borel and injective as before. Join every marker to its two endpoints, directing the edges toward lower ranks. The directed relation is Borel, with all edges joining opposite colors. Distinct same-color vertices in an orbit have a common neighbor. As both colors occur infinitely often in each orbit, this common-neighbor property rules out isolated vertices. For opposite-color vertices $x,y$ in the same orbit, take a neighbor $z$ of $x$. If $z\ne y$, the same-color property gives a common neighbor of $z$ and $y$. Thus the diameter is at most three. On $X_{\mathrm c}$ use the complete bipartite graphs above.
\end{proof}

\Needspace{12\baselineskip}
\begin{corollary}\label{cor:cycles}
Let $E$ be the orbit equivalence relation of a Borel action of a Polish
group on a standard Borel space. If $E$ is not Borel, every triangle-free
Borel graphing of $E$ with diameter at most two contains induced cycles
of lengths four and five.
\end{corollary}

\begin{proof}
If all distinct nonadjacent pairs had countably many common neighbors,
the Lusin--Novikov theorem \cite[Theorem~18.10]{Kechris} would make the
relation of sharing a common neighbor Borel on those pairs. With the
edges and diagonal this would make $E$ Borel. Thus some nonadjacent
pair has uncountably many common neighbors. Any two of them give an
induced four-cycle by triangle-freeness. By Theorem~\ref{thm:main},
some component is not bipartite. The five-cycle assertion for finite graphs is in \cite[Lemma~1 of the preprint]{MartinPaulusmaSmith}.
In a nonbipartite component, fix a vertex $v$. Its neighbors
are independent, so the distance-two layer must contain an edge $xy$.
Choose neighbors $a,b$ of $v$ adjacent to $x,y$, respectively.
Triangle-freeness gives $a\ne b$ and makes the cycle $vaxybv$ induced,
as in \cite[proof of Theorem~4.1]{HujdurovicMitrovic}.
\end{proof}

\section{Compact Cantor decompositions of uncountable orbits}\label{sec:rows}

The construction in Theorem~\ref{thm:decoder} starts from the orbitwise
comeager set $Z$. We now partition the entire uncountable-orbit locus into
copies of Cantor space, each compact in the homogeneous topology of its orbit.
The group-valued lifts must take values in a prescribed identity
neighborhood in $G$. This does not assert a continuous local
trivialization of the orbit space.
For locally compact Polish groups, the product representation of
Kechris \cite[Theorem~1]{KechrisSectionsII}, as stated in
\cite[Theorem~4.12]{KechrisCBER}, gives a Borel isomorphism of the orbit relation on $Y$
with the product of a countable Borel equivalence relation and the full
relation on $\mathbb R$. A Borel bijection $\mathbb R\times\K\to\mathbb R$
therefore gives an orbit-preserving Borel bijection $Y\times\K\to Y$.
The product representation alone ensures neither compactness of the rows
in the orbit topology nor continuous group-valued lifts in prescribed
identity neighborhoods.
Brian's partition theorem \cite[Theorem~4.4]{Brian} already gives a
partition of each uncountable homogeneous orbit into Cantor sets,
since such an orbit is completely metrizable and has no isolated
points. The method of attaching shrinking Cantor copies to an
uncovered point appears in \cite[proof of Lemma~2.1, (3)$\Rightarrow$(2),
and proof of Theorem~3.1, (3)$\Rightarrow$(1)]{Brian}. To obtain a jointly Borel parametrization
with continuous lifts, we use the prefix estimate in Theorem~\ref{thm:decoder} and reindex whole rows.

\Needspace{10\baselineskip}
\begin{theorem}\label{thm:rows}
Let $Y$ be the locus of uncountable orbits of a Borel Polish-group
action. For every identity neighborhood $U\subseteq G$ there are a
Borel bijection
\[
 Q\colon Y\times\K\longrightarrow Y
\]
and a Borel map $T\colon Y\times\K\to G$ with range contained in $U$ such that
\[
 T(x,a)x=Q(x,a),\qquad x\in Y,\ a\in\K.
\]
For every fixed $x$, the map $a\mapsto T(x,a)$ is continuous and
$a\mapsto Q(x,a)$ is a topological embedding of Cantor space into
the homogeneous orbit of $x$.
\end{theorem}

\begin{proof}
There is nothing to prove if $Y$ is empty. Otherwise choose a symmetric
open identity neighborhood $W$ with $WW^{-1}\subseteq U$. Let $D$ be the
complete metric used in the proof of Theorem~\ref{thm:decoder}. For $n\in\N$, choose
open identity neighborhoods $V_n$ satisfying
\[
 V_nV_n\subseteq W\cap B_D(1,2^{-n}).
\]
For each $x\in Y$, the set $q_x^{-1}(Z\cap Gx)$ is comeager in $G$.
Thus the Borel relation $\{((n,x),g):g\in V_n,\ gx\in Z\}$ has
nonmeager sections. Borel selection \cite[Corollary~18.7]{Kechris}
gives $u_n(x)\in V_n$, Borel in $(n,x)$, with $z_n(x)=u_n(x)x\in Z$.
See also \cite[proof of Proposition~2.1]{Grebik}.

Choose positive integers $m_n$ so that
$B_D(1,2^{-m_n}/2)\subseteq V_n$.
Fix a Borel injection $c\colon\N\times Y\times\K\to\K$ continuous
in the last variable by interleaving a Borel code of $(n,x)$ with $a$.
Partition $\N$ into infinite sets $I_j$, $j\in\N$, and define
$\iota(n,x,a)(k)=c(n,x,a)(j)$ for $k\in I_j$.
The codes of distinct triples differ at infinitely many coordinates.

Let $t_n(x,a)$ be obtained from $\iota(n,x,a)$ by replacing its first
$m_n$ bits with $\beta(z_n(x))\restriction m_n$. This is Borel and
continuous in $a$ for fixed $n,x$. Define
\[
 \begin{split}
 j_n(x,a)&=\gamma(z_n(x),t_n(x,a))z_n(x),\\
 h_n(x,a)&=\gamma(z_n(x),t_n(x,a))u_n(x).
 \end{split}
\]
By the prefix estimate in Theorem~\ref{thm:decoder},
\[
 \gamma(z_n(x),t_n(x,a))\in V_n,
 \qquad h_n(x,a)\in V_nV_n\subseteq W.
\]
Also $D(h_n(x,a),1)<2^{-n}$, uniformly in $x$ and $a$.
We have $j_n(x,a)=h_n(x,a)x$.

The map $(n,x,a)\mapsto j_n(x,a)$ is Borel and injective. In fact,
the address $\beta(j_n(x,a))=t_n(x,a)$ differs from $\iota(n,x,a)$
in only finitely many coordinates and hence determines $n,x,a$.
By the Lusin--Souslin theorem \cite[Corollary~15.2]{Kechris},
\[
 J=\{j_n(x,a):n\in\N,\ x\in Y,\ a\in\K\}
\]
is Borel, and the displayed parametrization has a Borel inverse.
Put $A=Y\setminus J$ and let
$B=A\sqcup(J\times\N)$ be a disjoint-union standard Borel space.

First construct a Borel bijection $P\colon B\times\K\to Y$.
For $x\in A$ send the address $0^\omega$ to $x$, and send
$0^n1\,{}^\frown a$ to $j_n(x,a)$. For $(x,n)\in J\times\N$,
send $a$ to $j_n(x,a)$. Distinct rows have disjoint images because
the $j_n$ form one injection and $A$ is disjoint from $J$.
Every point of $A$ occurs as the distinguished point of its row,
and every point of $J$ occurs through its unique representation
$j_n(x,a)$. Thus $P$ is a Borel bijection.

For a parameter $x\in A$ or $(x,n)\in J\times\N$, the row lies in $Gx$.
On the $A$-rows, take $1$ as the group lift at
$0^\omega$ and $h_n(x,a)$ at $0^n1\,{}^\frown a$.
The bound $D(h_n(x,a),1)<2^{-n}$ makes this lift continuous at
$0^\omega$, uniformly in the tails. On a $J\times\N$-row use
$h_n(x,a)$. These lifts lie in $W$ and are continuous in the
address. Each row of $P$ is therefore a compact copy of Cantor space
in the corresponding homogeneous orbit.

It remains to replace the parameter space $B$ by $Y$ while
preserving orbit membership. There is a class-preserving Borel
injection $f\colon Y\to B$ sending $x\in A$ to its $A$-parameter
and $x\in J$ to $(x,0)$. In the other direction take the injection
$g\colon B\to Y$ sending $x\in A$ to $x$ and $(x,n)$ to
$j_n(x,0^\omega)$. Both injections preserve the associated orbits. The Borel Cantor--Schr\"oder--Bernstein
construction \cite[Theorem~15.7]{Kechris} applied to $f$ and $g$ gives an orbit-preserving
Borel bijection $\theta\colon Y\to B$, agreeing with $f$ on one Borel
piece and with $g^{-1}$ on its complement.

Set $Q(x,a)=P(\theta(x),a)$ and let $H_b(a)$ be the
$W$-valued lift of the row with parameter $b$. On the piece
where $\theta(x)=f(x)$, take $T(x,a)=H_{\theta(x)}(a)$.
On the other piece, write $b=\theta(x)=g^{-1}(x)$.
Here $x=P(b,0^\omega)$, so use
\[
 T(x,a)=H_b(a)H_b(0^\omega)^{-1}\in WW^{-1}\subseteq U.
\]
The resulting lift is Borel and continuous in $a$ at each fixed
$x$. The map $Q(x,\cdot)$ is a continuous injection from compact
Cantor space into a Hausdorff homogeneous orbit, so it is a
topological embedding. This proves all assertions.
\end{proof}

For essentially countable orbit relations the conclusion of
Theorem~\ref{thm:rows} can also be obtained using the lacunary sections from
\cite[Theorem~0.1]{Grebik}. On each invariant piece let $S$ be the
chosen section and $V$ its lacunarity neighborhood. Choose $W$ and
$D$ as in the preceding proof. For every $n$, cover $G$ by a sequence
of open sets $(O_{n,j})_{j\in\N}$ with
$O_{n,j}^{-1}O_{n,j}\subseteq V$ and
$O_{n,j}O_{n,j}^{-1}\subseteq W\cap B_D(1,2^{-n})$.
Enumerate the pairs $(n,j)$ in a single sequence. At the stage for
$(n,j)$ write $O=O_{n,j}$. The sets $Os$, $s\in S$, are pairwise disjoint.
By induction, the union $F$ of the preceding orbitwise closures is
Borel with nowhere dense orbit traces. Then
$O\cap q_s^{-1}(Y\setminus F)$ is nonempty and open. By
\cite[Theorem~1.0.1]{ChenPointFree}, make $Y\setminus F$ open in a
compatible Polish topology with continuous action. The condition that a
compact subset of $G$ be contained in $O\cap q_s^{-1}(Y\setminus F)$ is now
Borel in the compact set and $s$. In the compact-set selection of
\cite[proof of Lemma~39]{AKL}, restricting to this nonempty open subset
and avoiding the closed nowhere dense cosets
$q_s^{-1}(\{\lambda s\})$, $\lambda\in\Lambda$, still allows selection
from a comeager family of compacts in that open subset on which $q_s$
is injective. Choose Cantor embeddings $k_{n,j,s}\colon\K\to G$ into the
selected perfect compacts, jointly Borel in $(s,a)$ at this stage. The copies
$q_s[k_{n,j,s}[\K]]$ miss $F$ and $\Lambda s$.
The union of these copies is Borel by Lusin--Souslin and is nowhere dense
in each orbit because the copies are compact, miss the dense sets
$\Lambda s$ in their respective orbits, and lie in disjoint open sets $Os$.
Choose a Borel sequence $(p_i(s))_{i\in\N}$ dense in the copy in $Os$.
A point $x$ belongs to the orbitwise closure of the union exactly when
for every $V'\in\mathcal V$ there are $s\in S\cap Gx$ and $i\in\N$ with
$p_i(s)\in V'x$. The orbit relation is Borel on this piece and $S\cap Gx$
is countable. The closure condition is Borel by Lusin--Novikov and the
Borel open-transporter relations in \cite[proof of Lemma~1.3]{Grebik}.
This completes the induction. By the open-transporter relations and Lusin--Novikov,
choose Borelly in $(n,x)$ the least $j$ with $x\in O_{n,j}s$ for some $s\in S$,
and the unique such $s$. The same relations and the closed-set
selection theorem \cite[Theorem~12.13]{Kechris}, applied in the open Polish
subspace $O_{n,j}$ of $G$, give a Borel choice $v(n,x)\in O_{n,j}$ with
$v(n,x)s=x$. With the Borel injection $c$ from the preceding proof, put
$j_n(x,a)=k_{n,j,s}(c(n,x,a))s$ and
$h_n(x,a)=k_{n,j,s}(c(n,x,a))v(n,x)^{-1}$.
The copies selected at different stages are disjoint, and within one stage
the sets $Os$ are disjoint. Within each copy, injectivity follows from that
of $c$ and $q_s\circ k_{n,j,s}$. The embedding values and the chosen element lie in
$O_{n,j}$, so $h_n(x,a)\in W\cap B_D(1,2^{-n})$. These lifts are continuous
in $a$ and satisfy $h_n(x,a)x=j_n(x,a)$. The row assembly
and reindexing then give the asserted decomposition.

\begin{corollary}\label{cor:cantor-action}
For every identity neighborhood $U\subseteq G$, the uncountable-orbit
locus $Y$ admits a free Borel action of the compact Cantor group
$(\K,\oplus)$, with coordinatewise addition modulo two, whose orbits
are compact in the homogeneous topology
of their respective $G$-orbits. There is a Borel map
$\rho\colon\K\times Y\to G$ taking values in $U$ such that
\[
 \rho(t,y)y=t\cdot y,\qquad
 \rho(s\oplus t,y)=\rho(s,t\cdot y)\rho(t,y).
\]
For each Cantor-group orbit $R$ equipped with the topology inherited from
the containing homogeneous $G$-orbit, the action $\K\times R\to R$ and
the restriction of $\rho$ to $\K\times R$ are continuous.
\end{corollary}

\begin{proof}
Choose an identity neighborhood $V$ with $VV^{-1}\subseteq U$ and
use $Q,T$ from Theorem~\ref{thm:rows} for $V$.
Write each point uniquely as $Q(x,a)$ and define
$t\cdot Q(x,a)=Q(x,a\oplus t)$. This is a free Borel action
with precisely the compact row images as its orbits.
Define $\rho$ by the usual coboundary formula, as for countable groups in \cite[pp.~66--67]{KechrisCBER}
\[
 \rho(t,Q(x,a))=T(x,a\oplus t)T(x,a)^{-1}.
\]
The inverse of $Q$ is Borel, so $\rho$ is Borel. Its values lie in
$VV^{-1}$. Since $T(x,a)x=Q(x,a)$, we have
$\rho(t,Q(x,a))Q(x,a)=Q(x,a\oplus t)$.
Cancellation gives the cocycle identity. On each row, $Q(x,\cdot)$ is a homeomorphism onto its image
and $T(x,\cdot)$ is continuous, giving the two continuity assertions.
\end{proof}

For the action just constructed, put $\beta_*(Q(x,a))=a$ and
$\gamma_*(y,b)=\rho(\beta_*(y)\oplus b,y)$. These maps satisfy
\eqref{eq:decoder} with $Z=C=Y$. The lift takes values in $U$, is
continuous in $b$, and satisfies $\gamma_*(y,\beta_*(y))=1$.
The decoder $\beta_*$ is continuous on each row. It cannot be continuous
on an entire connected homogeneous orbit, since it maps that orbit onto $\K$.

Even a smooth Borel equivalence relation with uncountable classes and a
Borel transversal need not admit the class-preserving Borel bijection of
Theorem~\ref{thm:rows}. Take the vertical-section relation on Mauldin's
closed set $M\subseteq[0,1]^2$ \cite[Example~3.2]{Mauldin}, as in
\cite[Example~3.10]{Schneider}. Each vertical section $M_p=\{t\in[0,1]:(p,t)\in M\}$ is uncountable
and compact, so $p\mapsto(p,\min M_p)$ is a Borel choice of representatives.
A class-preserving Borel injection $M\times\K\to M$ would give, by
restriction to this transversal, a Borel injection $[0,1]\times\K\to M$
preserving the first coordinate. A Borel code of the second coordinate
gives the reverse injection.
Borel Cantor--Schr\"oder--Bernstein would then give the parametrization
excluded by Mauldin.

\section{Bipartite graphings, outdegree and Borel selection}
\label{sec:selection}

An orientation of a Borel graph is Borel if its directed edge relation is
Borel. For a set $R$ in a product, $R_x=\{y:(x,y)\in R\}$ denotes its
section at $x$. Every nontrivial component of a bipartite graph of diameter
at most two is complete bipartite.
For an equivalence relation $E$ on $X$, a Borel selector is a Borel map
$s\colon X\to X$ with $s(x)Ex$ for every $x$ and $s(x)=s(y)$ whenever $xEy$ \cite[p.~120]{ChenKechris}.
For smooth Borel equivalence relations, Thornton relates Borel selectors to graphings
admitting a Borel orientation of outdegree at most one without a
diameter restriction \cite[Proposition~4.6]{Thornton}. For general Borel equivalence relations, we obtain a selector criterion
using bipartite Borel graphings of diameter at most two with Borel
orientations of finite outdegree at each vertex.

\begin{lemma}\label{lem:minimum}
Orient the edges of a nontrivial complete bipartite graph $K_{A,B}$
so that every vertex has finite outdegree $d(v)$. Then the set of
vertices minimizing $d$ is nonempty and finite.
\end{lemma}

\begin{proof}
Let $m$ be the minimum outdegree. Each side has at least $m+1$
vertices. Otherwise, say $1\le |B|\le m$, every vertex of $A$
would send an edge to all of $B$, forcing $m=|B|$ and all
vertices of $B$ to have outdegree zero, a contradiction.
Choose $m+1$ vertices of $B$. Every vertex in $A$ with outdegree $m$ receives an edge from at least one of them. The chosen vertices have finitely many outgoing neighbors altogether, so only finitely
many vertices of $A$ attain the minimum outdegree. Interchanging the
sides proves the result.
\end{proof}

\begin{lemma}
\label{lem:forward}
In the graph of Lemma~\ref{lem:minimum}, every vertex reaches a vertex of
minimum outdegree in at most three directed steps. Thus if $V$ is nonempty
and closed under outgoing neighbors, then
\[
 \min_{v\in V}d(v)=\min_{v\in A\cup B}d(v).
\]
\end{lemma}

\begin{proof}
Write $N^+(x)$ for the outgoing neighbors of $x$ and fix a vertex
$v$ of globally minimum outdegree. If $x$ and $v$ lie on the same
side and $d(x)>d(v)$, there is a point
$z\in N^+(x)\setminus N^+(v)$. The two edges give a directed path
from $x$ through $z$ to $v$. This is the neighbor comparison used in
\cite[Section~3.7.1]{BangJensenGutin}. The three-step argument below adapts
the proof of Lemma~1 of Gutin \cite[p.~415 of the Russian original]{GutinRadii}
with the arrows reversed.

Now take any vertex $x$. If $d(x)=d(v)$, no move is needed.
If $d(x)>d(v)$ and $x,v$ are on the same side, the preceding
argument applies. Otherwise choose $b\in N^+(x)$, which is
nonempty because $d(x)>d(v)\ge0$. Then $b$ is on the same side
as $v$. Either $d(b)=d(v)$ or the comparison gives a two-edge
directed path from $b$ to $v$. In every case $x$ reaches a
vertex of minimum outdegree within three steps. For $x\in V$ this
vertex also lies in $V$ by forward closure, proving the assertion.
\end{proof}

\Needspace{10\baselineskip}
\begin{theorem}
\label{thm:selector}
For any Borel equivalence relation $E$ on a standard Borel space
$X$, the following are equivalent.
\begin{enumerate}
\item $E$ admits a Borel selector.
\item $E$ admits a bipartite Borel graphing of diameter at most two
with a Borel orientation having finite outdegree at each vertex.
\item $E$ admits a bipartite Borel graphing of diameter at most two
with a Borel orientation having outdegree at most one.
\end{enumerate}
\end{theorem}

\begin{proof}
Assume (2) and denote the graph by $H$ and its directed edge
relation by $D$. Every nontrivial component is complete bipartite.
The outdegree function $d(x)=|D_x|$ is Borel by the
Lusin--Novikov theorem \cite[Theorem~18.10]{Kechris}.
Let $P(x,y)$ mean that $y$ is reachable from $x$ by a directed
path of length at most three, including a path of length zero.
Finite-section Borel relations are closed under composition by
Lusin--Novikov, so $P$ has nonempty finite sections and is Borel. By Lemma~\ref{lem:forward},
\[
 m(x)=\min\{d(y):P(x,y)\}
\]
is the minimum outdegree on the entire $E$-class of $x$, even
when that class is a singleton.
This minimum is Borel as a function of $x$, by finite-section
uniformization. In particular it is constant on $E$-classes.

The Borel set $S=\{x:d(x)=m(x)\}$ meets each nontrivial
$E$-class in a finite nonempty set by Lemma~\ref{lem:minimum}.
It meets each singleton class in exactly one point. Because $E$
is Borel, the relation
\[
 \{(x,y):xEy\text{ and }y\in S\}
\]
is Borel with nonempty finite vertical sections. Enumerating
these sections Borelly and choosing their minimum under a fixed
Borel linear order gives a Borel selector constant on each class.
This proves (1).

Conversely, if $s$ is a Borel selector, join each nonrepresentative
$x$ to $s(x)$ and orient the edge toward $s(x)$. The components
are stars of diameter at most two and the selected centers and
other vertices form a Borel bipartition. This proves (3).
The outdegree bound in (3) gives (2).
\end{proof}

In (2) of Theorem~\ref{thm:selector}, the given graphing itself has a
Borel proper two-coloring. With the selector $s$ obtained in the proof,
the two colors are determined by whether $xHs(x)$, since every
nontrivial component is complete bipartite.

The existence of a Borel selector in Theorem~\ref{thm:selector} cannot be
replaced by smoothness for an arbitrary Borel equivalence relation.
As in \cite[p.~128, Section~18.D]{Kechris}, take $P=\N^\N$ and a
closed set $R\subseteq P\times\N^\N$ with analytic non-Borel first
projection $A\subseteq P$. On $R$, declare two points equivalent exactly when they have the same first coordinate. This is a smooth Borel
equivalence relation. If it had a Borel transversal, the first projection
would map that transversal bijectively onto $A$. By Lusin--Souslin,
$A$ would be Borel, a contradiction. For countable Borel equivalence relations, smoothness is equivalent
to the existence of a Borel transversal \cite[p.~120]{ChenKechris}.

\begin{corollary}
\label{cor:polish-smooth}
Let $E$ be the orbit equivalence relation of a Borel action of a
Polish group on a standard Borel space. The following are equivalent.
\begin{enumerate}
\item $E$ is smooth.
\item $E$ admits a Borel selector.
\item $E$ has a bipartite Borel graphing of diameter at most two
with a Borel orientation of finite outdegree at every vertex.
\item $E$ has such a graphing with outdegree at most one.
\end{enumerate}
\end{corollary}

\begin{proof}
Suppose (1) holds. By the topological realization theorem
\cite[Theorem~1.1]{BK}, realize the action continuously on a
Polish space with the same Borel structure. Since $E$ is countably
separated, Burgess's theorem \cite[main theorem]{Burgess} gives a
Borel transversal and hence a Borel selector, proving (2).
A Borel selector is a Borel reduction to equality, so
(2)$\Rightarrow$(1).
Theorem~\ref{thm:selector} gives (2)$\Rightarrow$(4), and
(4)$\Rightarrow$(3) follows from the outdegree bound. Under (3),
Theorem~\ref{thm:main} makes $E$ Borel, so
Theorem~\ref{thm:selector} gives (2).
\end{proof}

\begin{proposition}
\label{prop:bip-cardinal}
Let $A,B$ be nonempty sets. An orientation of $K_{A,B}$ with
finite outdegree at every vertex exists if and only if one side
is finite or both sides are countable.
\end{proposition}

\begin{proof}
For the necessity, we use the outdegree obstruction for complete bipartite
graphs in \cite[p.~9 of the author version]{Thomassen}.
If both sides are infinite and $A$ is uncountable, choose distinct
$b_n\in B$. Each $b_n$ has finitely many outgoing neighbors,
so some $a\in A$ receives no edge from any $b_n$. Every edge
between $a$ and $b_n$ then points outward from $a$, a contradiction.
The symmetric argument handles uncountable $B$.
If a side is finite, orient every edge from the other side into
it. If $A=\{a_i:i\in\N\}$ and $B=\{b_j:j\in\N\}$, orient
$a_i$ toward $b_j$ exactly when $j<i$. The outdegrees are
$d(a_i)=i$ and $d(b_j)=j+1$.
\end{proof}

For countable outdegree, a Borel countable complete section replaces the
selector. Such a section is a Borel set meeting each class in a nonempty
countable set \cite[condition (B)]{Grebik}.
For any Borel equivalence relation $E$ on a standard Borel space,
a bipartite Borel graphing of diameter at most two with a Borel
orientation of countable outdegree exists exactly when $E$ admits such a section.
For necessity, let $H$ be such a graph and $D$ its orientation.
The argument does not require the connectedness relation to be Borel. Each nontrivial component is
complete bipartite, with Borel sides given by the neighbor sets of the
endpoints of any edge in that component. If both sides were
uncountable, atomless Borel probability measures on them and Fubini's
theorem would give product measure zero to the edges in each direction,
contradicting that the two directions cover the product.
Alternatively, take Borel isomorphisms from the two uncountable sides onto the two
cosets of $\K\times\{0\}$ in the compact group
$(\K,\oplus)\times(\mathbb Z/2\mathbb Z)$ and apply
\cite[Theorem~3.7]{Thornton} to the distance graph defined by the
nontrivial coset.

The set $A_0=\{x:H_x\text{ is uncountable}\}$ is analytic by the
Mazurkiewicz--Sierpi\'nski theorem \cite[Theorem~29.19]{Kechris}.
Its set of neighbors is analytic and
disjoint from $A_0$. By Lusin separation
\cite[Theorem~14.7]{Kechris}, take a Borel superset $A$ of $A_0$
disjoint from those neighbors. On each uncountable component, $A$ is
exactly the countable side. The set
$S=A\cup\{x:D_x\cap A=\varnothing\}$ is Borel by Lusin--Novikov.
A component missing $A$ is contained in $S$. On an uncountable component,
all points of $S\setminus A$ belong to $D_s$ for any fixed $s$ on its
countable side. Thus $S$ meets every component in a nonempty countable set.
By Lusin--Novikov, the identity on $S$ and a choice from $D_x\cap A$ off $S$
give a Borel retraction onto $S$ taking each vertex into its own component.
It reduces the connectedness relation to its restriction to $S$.

Conversely, assume $E$ is Borel and admits such a section $S$. Apply the
bit comparison from the proof of Theorem~\ref{thm:main} using Borel enumerations of the countable
classes of $E\restriction S$ instead of $\Lambda$-orbits. Take one side
of that partition together with the singleton classes of
$E\restriction S$. The resulting Borel subset of $S$ meets every
$E$-class and splits every nonsingleton $E$-class contained in $S$.
It also splits each class meeting $X\setminus S$. The edges across
this subset and its complement within each class, directed toward
the subset, give the required graphing with a Borel proper two-coloring.
This does not mean that every graphing satisfying the countable-outdegree
condition is Borel two-colorable. For an irrational rotation $T$ of the
circle, join $x$ to $T^{2k+1}x$ for $k\in\mathbb Z$. The components are
countable complete bipartite graphs of diameter two. Orienting by a Borel
linear order gives countable outdegree. A Borel two-coloring would give
two $T^2$-invariant color classes exchanged by $T$, contrary to the
ergodicity of $T^2$ and invariance of Lebesgue measure under $T$.

For Polish-group orbit relations, a bipartite Borel graphing of diameter
at most two implies Borelness by
Theorem~\ref{thm:main}. By \cite[Theorem~4.6 and preceding discussion]{KechrisCBER}
and Lusin--Novikov, the complete-section condition is equivalent to
essential countability. For general Borel equivalence relations, essential countability
need not give such a section. The smooth relation on $R$ after
Theorem~\ref{thm:selector} is Borel bireducible with equality on $\K$.
By \cite[Theorem~29.20]{Kechris}, $R$ contains a Cantor set on
which the first projection is injective. A Borel countable complete
section would project onto the non-Borel set $A$ with countable fibers,
contrary to Lusin--Novikov.

\section{The bipartite diameter-three bound with finite outdegree}
\label{sec:finite-outdegree}

The bipartite graphing constructed in the proof of Theorem~\ref{thm:main} admits a Borel orientation
of outdegree at most two on the uncountable-orbit locus.
For countably infinite classes we give a corresponding construction
with finite outdegree at each vertex, though the outdegrees need not be
uniformly bounded. This distinction arises even for actions of countable groups.
\Needspace{8\baselineskip}
\begin{proposition}\label{prop:countable-two-colors}
Every countable Borel equivalence relation on a standard Borel
space admits a bipartite Borel graphing of componentwise diameter
at most three with a Borel proper two-coloring and a Borel
orientation of finite outdegree at every vertex.
\end{proposition}

\begin{proof}
Write $E$ for the given countable Borel equivalence relation.
On finite classes, choose the least point of each class in a fixed
Borel linear order and take stars directed toward them, with one color
for representatives and the other for the remaining vertices.
We work on the invariant Borel set of infinite classes, where every
class is countably infinite.

We use the two-to-one levels from Miller's single-ended graphing construction
\cite[Lemma~4.2 and proof of Theorem~4.1 in the author version]{MillerEnds}.
The infinite-class locus has a Borel partition $(X_n)_{n\in\N}$ and two-to-one Borel
surjections $f_n\colon X_n\to X_{n+1}$ with graphs contained in $E$.
Here we may give this locus a Polish topology inducing its given Borel
structure. Put $f=\bigcup_n f_n$. For $w\in X_k$ let $r(w)=k$,
color $w$ by the parity of $k$, and put
\[
 P(w)=\bigcup_{j=0}^k (f^j)^{-1}(\{w\}).
\]
The $j$th inverse image has $2^j$ elements in $X_{k-j}$, so
$|P(w)|=2^{k+1}-1$.

By Lusin--Novikov \cite[Theorem~18.10]{Kechris}, choose Borel functions
$e_i$ on the infinite-class locus with $\{e_i(x):i\in\N\}=[x]_E$.
Set $L_n(x)=\{x\}\cup\{e_i(x):i<n\}$. The Borel relations
$\{(x,y):y\in L_n(x)\}$ increase to $E$ on that locus and have sections
of size at most $n+1$. Define
\[
 B(w)=\bigcup_{v\in P(w)}L_{r(w)}(v).
\]
The relation $z\in B(w)$ is Borel by Lusin--Novikov, and
$|B(w)|\le(2^{r(w)+1}-1)(r(w)+1)$.
Draw an arrow from $w$ to each point in $B(w)$ of lower rank and
opposite color. This gives a Borel orientation with finite outdegree.

For distinct points $x,y$ of the same color in an $E$-class, choose
$n>\max\{r(x),r(y)\}$ of the opposite parity with $y\in L_n(x)$.
Then $w=f^{n-r(x)}(x)$ has rank $n$, and $x\in P(w)$ implies
$x,y\in B(w)$. Thus both points are adjacent to $w$.
If $x,y$ belong to the same $E$-class and have opposite colors, then
$x\in P(f(x))\subseteq B(f(x))$ and $r(f(x))=r(x)+1$. Thus $f(x)$
is adjacent to $x$ and has the color of $y$. If $f(x)\ne y$, the
preceding argument gives a common neighbor of $f(x)$ and $y$. Thus
$x$ and $y$ have distance at most three. All edges
stay in their original classes. Adding the finite-class stars proves
the result.
\end{proof}

\begin{theorem}
\label{thm:finite-two-colors}
For every Borel action of a Polish group on a standard Borel
space, the orbit relation admits a bipartite Borel graphing
of diameter at most three with a Borel proper two-coloring and a Borel
orientation having finite outdegree at every vertex. On every uncountable orbit
the outdegree may be bounded by two.
\end{theorem}

\begin{proof}
Apply Proposition~\ref{prop:countable-two-colors} to the
countable-orbit locus $X_{\mathrm c}$. On $Y$, take the
rank-decreasing orientation of the bipartite marker graph in the proof of
Theorem~\ref{thm:main}. A vertex is the marker of at most one triple,
so it has at most two outgoing edges. The disjoint union of the two
graphings retains their Borel two-colorings and gives the asserted bounds.
In fact all directed paths starting at a vertex have length bounded by
its rank, taking rank one for leaves and zero for centers of the
finite-class stars.
\end{proof}

If a graphing must be bipartite and admit a Borel orientation of finite
outdegree at each vertex, Corollary~\ref{cor:polish-smooth}
shows that the diameter bound cannot be reduced from three to
two for a nonsmooth Polish orbit relation. The eventual-agreement
relation $E_0$ on $\K$ supplies a countable nonsmooth example \cite[Theorem~2.1(d)]{ChenKechris}.

\section{Uniformly bounded and pointwise finite outdegree}
\label{sec:uniform}

Dropping the bipartiteness requirement allows a diameter bound of two.
We now ask when the finite outdegrees can be bounded uniformly.
Recall that a countable Borel equivalence relation $F$ with all classes
infinite is \emph{compressible} if there is an injective Borel map
$T$ from its underlying space to itself with $T(x)Fx$ such that
the complement of its range meets every $F$-class \cite[p.~121]{ChenKechris}.

\begin{proposition}\label{prop:pointwise-two}
Every countable Borel equivalence relation admits a Borel
graphing of diameter at most two with a Borel orientation
having finite outdegree at every vertex. Consequently every
Polish-group orbit equivalence relation has such a graphing.
On the locus of uncountable orbits of the Polish-group action,
the outdegree can be bounded by two.
\end{proposition}

\begin{proof}
Write $E$ for the given countable relation. Use the ranks and the
finite sets $B(w)$ from the proof of
Proposition~\ref{prop:countable-two-colors}. Draw an arrow from $w$ to every
point in $B(w)$ of lower rank, regardless of color. For distinct equivalent
points $x,y$ on the infinite-class locus, choose $n>\max\{r(x),r(y)\}$
with $y\in L_n(x)$. With $w=f^{n-r(x)}(x)$, both points lie in $B(w)$
at lower ranks, so their distance is at most two. The orientation remains
Borel with finite outdegree. On finite classes, use stars directed toward
their centers.

For a Polish-group action use this construction on $X_{\mathrm c}$
and the ranked three-color graphing from the proof of Theorem~\ref{thm:main}
on $Y$. In the latter graph, orient every edge from the higher to the
lower rank. Each marker has at most two lower neighbors, so
the outdegree is at most two on $Y$.
\end{proof}

\begin{theorem}
\label{thm:uniform}
Let $E$ be the orbit equivalence relation of a Borel Polish-group
action. Let $X_{\infty,\mathrm c}$ be the Borel locus of countably
infinite classes, and put $E_{\infty,\mathrm c}=E\restriction
X_{\infty,\mathrm c}$. The following are
equivalent.
\begin{enumerate}
\item $E_{\infty,\mathrm c}$ is compressible.
\item $E$ has a Borel graphing of finite diameter in every
component, with a Borel orientation whose outdegree has a
common finite upper bound.
\end{enumerate}
When these conditions hold, the graphing in (2) may be chosen
triangle-free with diameter at most two, a Borel proper
three-coloring, and outdegree at most two. Alternatively, one can
achieve diameter at most three with a Borel proper two-coloring
and a Borel orientation of outdegree at most two.
\end{theorem}

\begin{proof}
Assume (2) and restrict the graphing and its orientation to
$X_{\infty,\mathrm c}$. Write $d^+$ and $d^-$ for the outdegree and
indegree functions of this restriction, and let $M$ be a common finite
upper bound for $d^+$. Every component has an infinite-degree vertex,
since a connected locally finite graph of finite diameter is finite.
These vertices form a Borel complete section by Lusin--Novikov.
For any $E_{\infty,\mathrm c}$-invariant probability measure $\mu$,
this section has positive measure, since the saturation of a null set under a countable Borel
equivalence relation is null for an invariant measure. Hence
$\int(d^++d^-)\,d\mu=\infty$. Invariance and the decomposition of
the oriented edges into partial Borel bijections give, as in
\cite[proof of Proposition~2.1]{Thornton},
\[
 \int d^-\,d\mu=\int d^+\,d\mu\le M,
\]
contradicting the infinite integral above. Thus (2) rules out invariant probability measures on
$X_{\infty,\mathrm c}$, and Nadkarni's theorem
\cite[Theorem~5.6]{KechrisCBER} gives (1).

Conversely assume (1) and write $F=E_{\infty,\mathrm c}$.
The amplification theorem of Dougherty, Jackson and Kechris
\cite[2.5]{DJK}, as stated in \cite[Proposition~5.23(a)]{ChenKechris}
and \cite[Proposition~3.23(v)]{KechrisCBER}, asserts that $F$ is Borel
isomorphic to $F\times I_{\N}$, where $I_{\N}$ is the full relation on $\N$.
Here we use a Borel compression $T$ of $F$ directly. Put
$A=X_{\infty,\mathrm c}\setminus T[X_{\infty,\mathrm c}]$.
The sets $T^n[A]$ are Borel and pairwise disjoint. Assign rank $r(x)=n$
on $T^n[A]$ and rank zero elsewhere. By Lusin--Novikov
\cite[Theorem~18.10]{Kechris}, choose $b(x)\in A\cap[x]_F$ Borelly.
The map $(x,y)\mapsto b(x)$ on distinct $F$-equivalent pairs has
countable fibers, so another application gives a Borel code
$k(x,y)\in\N$ injective on each fiber. Set
\[
 m=1+\max\{r(x),r(y)\},\qquad w=T^{2^m(2k(x,y)+1)}(b(x)).
\]
The rank of $w$ exceeds both endpoint ranks. Since the chains starting in $A$ are disjoint, $w$ determines its root
and exponent. The odd part of the exponent determines $k(x,y)$. Thus the marker map is injective, and its image and endpoint
maps are Borel by Lusin--Souslin. Apply the rank rule in the proof of
Theorem~\ref{thm:main}, orienting toward lower ranks to obtain outdegree
at most two.
On $Y$, use the triangle-free graphing from the proof of
Theorem~\ref{thm:main}, directing edges toward lower ranks. On finite
classes, use stars directed toward their centers. The disjoint union of
the three graphings gives the required graphing of diameter at most two.

For the bipartite version, color the domain of $F$ by rank parity and use markers only
for distinct same-color pairs. Use the exponent
$2^m(2k(x,y)+1)+\varepsilon$, where $\varepsilon\in\{0,1\}$ is opposite
to the common endpoint parity. Writing $e$ for this exponent, we recover
$\varepsilon=e\bmod 2$ since $m\ge1$. The odd part of $e-\varepsilon$
is $2k(x,y)+1$, so the marker still determines its endpoints and has
rank greater than both endpoint ranks.
Join every marker to both endpoints, directing edges toward lower ranks.
The resulting orientation is Borel and has outdegree at most two. Each class has infinitely many points of each color along
a chain from $A$. Within each class, distinct same-color vertices have a
common neighbor. The argument for the bipartite graphing in the proof of
Theorem~\ref{thm:main} gives diameter at most three.
On $Y$, use the bipartite marker graph from that proof and retain the
same directed stars on finite classes. In both constructions every arrow
goes from a higher rank to a lower one.
\end{proof}

The coin-flip measure on $2^\N$ is invariant under the nonsmooth
eventual-agreement relation $E_0$. In the diameter-two graph of \cite[Proposition~3.6]{ArantArithmetic},
orient an edge from an endpoint beginning with $0^n1$ toward the other
endpoint if the two agree beyond $n$. If both directions qualify, choose
one by a fixed Borel linear order. A vertex beginning with $0^n1$ then has
at most $2^{n+1}-1$ outgoing neighbors, and $0^\omega$ has none. Thus the pointwise finiteness in Proposition~\ref{prop:pointwise-two} cannot
in general be strengthened to a uniform bound (Theorem~\ref{thm:uniform}).

To determine when outdegree one suffices, let $H$ be a Borel graph with a
Borel orientation of outdegree at most one.
Its successor map $f$, fixing sinks, is Borel by Lusin--Novikov.
Along a simple path of length $k$ from $x$ to $y$, the arrows point toward
a common vertex since no vertex has two outgoing edges. Hence
$f^i(x)=f^j(y)$ for some $i+j=k$.
Conversely such an equality gives a walk of length at most $i+j$.
Thus the connectedness relation is the Borel tail equivalence relation
of $f$ \cite[p.~8 of the author version]{ConleyMiller}, and the distance
between connected vertices is the least such $i+j$.
If the forward orbit of $x$ has no repetition, then
$f^i(x)=f^j(f^n(x))$ forces $i=j+n$. The distance from $x$ to $f^n(x)$
is therefore $n$ for every $n$. Thus finite component diameter forces
each forward orbit to repeat.
All vertices in a component reach the same eventual cycle, possibly a
fixed point. Its least point in a fixed Borel linear order gives a Borel selector as in
\cite[proof of Theorem~4.3]{Thornton}, using the first repetition of the iterates.
Conversely a Borel selector gives the star graphing from the proof of Theorem~\ref{thm:selector}.
Thus an equivalence relation has a Borel graphing with finite component
diameters and a Borel orientation of outdegree at most one exactly when
it has a Borel selector. For Polish group actions, Corollary~\ref{cor:polish-smooth}
shows that this condition is equivalent to smoothness of the orbit relation.
The outdegree bound of two in Theorem~\ref{thm:uniform} is sharp for
$E_0\times I_{\N}$, the orbit relation of the product of the finite-bit-flip
action on $\K$ and a transitive countable-group action on $\N$.
This relation is compressible by $(x,n)\mapsto(x,n+1)$ and is nonsmooth
since $x\mapsto(x,0)$ reduces $E_0$ to it. For the same relation the
bipartite diameter bound is sharp by Corollary~\ref{cor:polish-smooth}.

\section{Limits of graphing and coding for analytic equivalence relations}
\label{sec:analytic-boundary}

The proof of the bipartite diameter-two criterion uses Borelness of the
singleton-orbit locus of a Borel Polish-group action. In a general Borel graph, the
isolated-vertex set need not be Borel.

\begin{lemma}
\label{lem:isolated-locus}
Suppose $H$ is a Borel graph on a standard Borel space and every
component of $H$ is bipartite with diameter at most two.
If its set $I$ of isolated vertices is Borel, then the
connectedness relation $E_H$ is Borel. If, in addition, $H$
has a Borel orientation of finite outdegree at each point,
then $E_H$ has a Borel selector.
\end{lemma}

\begin{proof}
The isolated-vertex argument in the proof of Theorem~\ref{thm:main}
gives the first assertion without assuming that $E_H$ comes from a
Polish-group action. Under the orientation hypothesis,
Theorem~\ref{thm:selector} applies to the Borel equivalence relation $E_H$.
\end{proof}

Let $H$ be a Borel graph on a standard Borel space $X$ with bipartite
components of diameter at most two and a Borel orientation $D$ of countable
outdegree. We do not assume that the set of isolated vertices is Borel.
Let $S$ be the set of sinks and put
$L=\{(x,y):\exists z\ (xDz\text{ and }zHy)\}$. Both $S$ and $L$
are Borel by the Lusin--Novikov theorem \cite[Theorem~18.10]{Kechris}.
In each nontrivial component all sinks lie on one side, and every
opposite-side vertex points to all of them, so there are at most countably many.
If two distinct nonadjacent vertices in the same component are not both
sinks, every outgoing neighbor of either vertex is a common neighbor.
Write $\Delta_X=\{(x,x):x\in X\}$. Hence $E_H=\Delta_X\cup H\cup L\cup L^{-1}\cup(E_H\restriction S)$,
so $E_H$ is Borel exactly when $E_H\restriction S$ is Borel.

If the orientation has finite outdegree at every vertex, let $M$ be the
set of vertices of minimum outdegree in their respective components.
The minimum-outdegree argument in the proof of Theorem~\ref{thm:selector}
shows that $M$ is Borel and meets each component in a nonempty finite set,
without requiring $E_H$ to be Borel. By Lusin--Novikov,
choose for each vertex a point of $M$ reachable within three directed
steps, fixing $M$ pointwise. Write $p$ for this Borel retraction. It reduces $E_H$ to
$E_H\restriction M$. To obtain a Borel proper two-coloring of $H$,
consider the restriction $H\restriction M$. Its components are finite,
so its connectedness relation is Borel by Lusin--Novikov. Color each vertex of
$M$ by whether it is adjacent to the least vertex of its component in
this restriction, under a fixed Borel linear order. If the minima in
an original component lie on only one side, they all receive color zero.
Otherwise their colors distinguish the two sides. Give $x$ the color
of $p(x)$ when they are nonadjacent and the opposite color when they
are adjacent. This colors $H$ without requiring $E_H$ to be Borel.

For bipartite components of diameter at most two, Borelness of the
isolated-vertex set is sufficient but not necessary for Borelness of
the connectedness relation. To see the distinction,
use $P,R,A$ from the smooth counterexample following
Theorem~\ref{thm:selector}. For $j=1,2$ take the space
$(P\times\{0,\ldots,j-1\})\sqcup R$ and direct each leaf $(p,t)\in R$
toward the $j$ roots over $p$ in the first summand. For $j=2$ this combines
the constructions in \cite[Propositions~3--4]{AKL}. Both Borel graphs have
diameter at most two and Borel two-colorings. The orientations are Borel
with outdegree at most $j$.
Their isolated roots lie exactly over the non-Borel set $P\setminus A$.
For $j=1$ connectedness is equality of the first coordinate and the root
map is a Borel selector. For $j=2$ the two roots over $p$ are connected
exactly when $p\in A$. Hence $E_H$ and its restriction to the roots are
non-Borel, and the latter is not Borel graphable by
\cite[Proposition~2(3)]{AKL}. The two-root connectedness relation admits no
Borel graphing with a Borel orientation of outdegree at most one, even
without a diameter bound, by the successor-map argument in
Section~\ref{sec:uniform}.

A further distinction from Polish-group orbit relations concerns the Borel coding
property of \cite[Definition~38]{AKL}. It requires a Borel map $f$ into $\K$ such that for every class $B$ and real $b$ some
$x\in B$ satisfies $b\le_T f(x)$, where $\le_T$ denotes Turing reducibility.
Unlike the witness coding property, it does not require
computing a witness to equivalence. Arant, Kechris and Lutz give a Borel
graphable relation without this property in \cite[Theorem~53]{AKL}.
Let $\mathrm{LO}$ be the space of linear orders on $\N$, coded by their
strict order relations in $2^{\N\times\N}$. Put
$P_*=\{(L,r)\in\mathrm{LO}\times\K:L\le_T r,\ 0\text{ is least in }L\}$.
The set $P_*$ is Borel since, for each oracle program, computing the
order relation of $L$ from $r$ is a Borel condition.
The relation $E_*$ of Arant, Kechris and Lutz on $P_*\times\K$ never
relates points in different $(L,r)$-slices \cite[p.~42, definition preceding Proposition~57]{AKL}.
In each $(L,r)$-slice
there is one class if $L$ is ill-founded. Otherwise there are two classes,
according to whether the last coordinate is generic relative to the
jump hierarchy $r^{(L)}$ of \cite[Notation~54]{AKL}. A real is generic
relative to an oracle if, for every set of finite binary strings
computably enumerable relative to that oracle, it has a prefix in the
set or one with no extension in the set \cite[pp.~41--42]{AKL}. By
\cite[Propositions~57 and~60--61]{AKL}, $E_*$ is analytic and Borel graphable
but fails the Borel coding property.

Every class is uncountable. For any fixed oracle, the generic reals
form a comeager set in $\K$, while the perfect set of reals with all
even coordinates zero consists of nongeneric reals \cite[proof of Proposition~58, Case~2]{AKL}. Finite bit
changes preserve genericity, so a prescribed finite prefix of the last
coordinate can be realized by a Borel class-preserving map.
On the full space $\mathrm{LO}\times\K\times\K$, extend $E_*$ by taking
one class for each $(L,r)$-slice outside $P_*$. The extension is Borel
graphable by combining a Borel graphing of $E_*$ with complete graphs on
those remaining slices. It still fails the Borel coding property since
any coding map for the extension would restrict to one for $E_*$.
In particular neither relation admits a classwise surjective Borel map
into $\K$. If either relation arose from a Borel action of a Polish
group, Theorem~\ref{thm:decoder} would give such a map by extending
its decoder to be constant off $C$. Thus the orbitwise decoder conclusion does not extend to all Borel
graphable relations, even when all classes are uncountable.

\section{Conclusion}

The diameter-two construction on the uncountable-orbit locus rests on
the common decoder. The binary refinements control successive group
products so that their limit realizes the prescribed address. Decoding
from the resulting point makes the marker map injective on triples
encoding pairs of points in an orbit. Combining the resulting graph with
the graphing on the countable-orbit locus gives a Borel graphing of
diameter at most two on the original standard Borel space.
The decoder and small-move estimates also give a Borel partition of the
uncountable-orbit locus into Cantor sets compact in their orbit topologies. The finite-outdegree results relate the diameter and
coloring bounds to Borel selectors and compressibility.
The examples in Section~\ref{sec:analytic-boundary}, including the
coding obstruction from \cite[Proposition~61]{AKL}, illustrate the
limits of these arguments for general analytic equivalence relations.

\begingroup\small\raggedright

\endgroup
\end{document}